\documentclass[pdflatex,sn-mathphys-num]{sn-jnl}% Math and Physical Sciences Numbered Reference Style
\usepackage{graphicx}%
\usepackage{multirow}%
\usepackage{amsmath,amssymb,amsfonts}%
\usepackage{amsthm}%
\usepackage{mathrsfs}%
\usepackage[title]{appendix}%
\usepackage{xcolor}%
\usepackage{textcomp}%
\usepackage{manyfoot}%
\usepackage{booktabs}%
\usepackage{algorithm}%
\usepackage{algorithmicx}%
\usepackage{algpseudocode}%
\usepackage{hyperref}
\usepackage{listings}%
\theoremstyle{thmstyleone}%
\newtheorem{theorem}{Theorem}%  meant for continuous numbers
\newtheorem{proposition}[theorem]{Proposition}% 
\newtheorem{lemma}{Lemma}%
\newtheorem{corollary}{Corollary}%

\theoremstyle{thmstyletwo}%
\newtheorem{example}{Example}%
\newtheorem{remark}{Remark}%

\theoremstyle{thmstylethree}%
\newtheorem{definition}{Definition}%

\begin{document}

\title[Implicit linear difference equations with generalized periodic inhomogeneity]{Implicit linear difference equations with generalized periodic inhomogeneity}


\author[1,2]{\fnm{Sergiy} \sur{Gefter}}\email{ gefter@karazin.ua}

\author*[2,1]{\fnm{Anna} \sur{Goncharuk}}\email{anna.goncharuk@karazin.ua}
\equalcont{These authors contributed equally to this work.}


\affil*[1]{\orgdiv{Department}, \orgname{B. Verkin Institute for Low Temperature Physics and Engineering of the National
		Academy of Sciences of Ukraine}, \orgaddress{\street{47 Nauky Ave.}, \city{Kharkiv}, \postcode{61103}, \state{Kharkivska obl.}, \country{Ukraine}}}

\affil[2]{\orgdiv{School of Mathematics and Computer Sciences}, \orgname{V.N. Karazin Kharkiv National University}, \orgaddress{\street{4 Svobody sqr.}, \city{Kharkiv}, \postcode{61022}, \state{Kharkivska obl.}, \country{Ukraine}}}


\abstract{We consider an implicit linear difference equation over a commutative ring. We focus on the case in which the inhomogeneous term has a special form, referred to as generalized periodicity. In this setting, under certain conditions, we obtain an explicit representation of the solution. For certain classes of non-Archimedean topological rings, we establish conditions on the coefficients of the equation that ensure that its solution can be expressed explicitly. In the case of the ring of integers, we formulate sufficient conditions for the explicit solvability of the equation using P\'{o}lya and Pisot theorems on integer-valued entire functions.}




\maketitle

\section{Introduction}\label{sec1}

Let $R$ be an arbitrary commutative integer domain.
Consider the following implicit linear difference equation of $m$-th order with the constant coefficients
\begin{equation}\label{EQ}
	a_mw_{n+m}+a_{m-1}w_{n+m-1}+\ldots+a_1w_{n+1}+a_0w_n=f_n,\ a_m, a_0\neq 0,\ n\in\mathbb{N}_0,
\end{equation}
where the coefficients $a_0, a_1, \ldots, a_m$ and all elements of the sequence $\{f_n\}_{n=0}^\infty$ belong to the ring $R$, and $a_m$ is non-invertible. We are looking for a sequence $\{w_n\}_{n=0}^\infty\in R^{\mathbb{N}_0}$ that satisfies this equation. 

Note that a non-homogeneous implicit equation may have no solutions at all (see \cite{GGG}). For example, if $R=\mathbb{Z}$, then the equation $2w_{n+1}+w_n=1$ has no solutions (although if $R$ is the localization $\mathbb{Z}_{(2)}$ of the ring of integers at $2$, then this equation has a unique solution $w_n=\frac13,\ n\in \mathbb{N}_0$). Furthermore, for the random sequence of integers $f_0, f_1, f_2, \ldots$, the implicit difference equation $2w_{n+1}+w_n=f_n$ has no solutions over the ring of integers (see \cite{MAG}).

For different rings, first-order equations with quasi-polynomial and periodic non-homogeneity were studied in \cite{GGP-2023}.

Some conditions for the uniqueness of the solution of the equation \eqref{EQ} of the $m$-th order in a ring with non-Archimedean valuation were obtained in \cite{G-2021}. When this ring is complete, we also obtained the conditions for the existence of the solution. This solution can be written down in the form of a series converging under the valuation. However, these conditions for the existence and uniqueness of the solution imposed rather strict restrictions on the coefficients. In the case that the ring is not complete, it is possible to guarantee the uniqueness of the solution and find the solution in the completion of the ring, but it is often impossible to determine whether it belongs to the ring. For example, for an equation with integer coefficients we can only guarantee the existence of the solution over the ring of $p$-adic integers (see the example above for $p=2$).

In the present article, we study equations with a special type of non-homogeneity, which we call generalized periodic non-homogeneity (see Definition \ref{g-p}).

In Section \ref{sec-arbitrary} we consider the case of arbitrary commutative ring and we show that if there exists a unique solution of equation \eqref{EQ}, then it must also be generalized periodic (see Theorems \ref{rec_inh} and \ref{mainth}), which allows us to find it explicitly. We illustrate the theorems with examples in different rings, such as the ring of polynomials and the ring of integers.

Sections  \ref{sec-quasi} and \ref{sec-integers} are devoted to specific classes of rings for which the uniqueness of the solution can be established, thereby allowing us to apply Theorems \ref{rec_inh} and \ref{mainth}.

In Section \ref{sec-quasi} we consider rings equipped with non-Archimedean quasi-norm (see Definition \ref{quasi-norm-def}). This quasi-norm is induced by the non-Archimedean quasi-valuation (see \cite{Anjom-Hosseini} and \cite{ShS}). In particular, it can be introduced on a local Noetherian integral domain with ideal $\mathcal I$. The equation over such a ring with the coefficients satisfying the conditions of the theorems in the article \cite{G-2021} has no more than one solution. Then we write down the solution as a convergent series with respect to the  $\mathcal I$-adic norm (see Theorem \ref{non-complete}). This allows us to find the sums of some \(\mathcal I\)-adic series (Theorem \ref{p-sums}). To the best of the authors' knowledge, such general series have not been studied before.

Section \ref{sec-integers} is devoted to the case where $R$ is the ring of integers. 
Since we have established existence and uniqueness conditions (see Theorem \ref{th-from-v}) for the ring $\mathbb{Z}_p$, we can use them to guarantee uniqueness in the ring of integers. However, the assumptions of this theorem are rather restrictive for equations of degree greater than one. In some cases where these results cannot be applied, uniqueness can be obtained from the theorems of P\'{o}lya and Pisot (see \cite{Cahen-Chabert} and \cite{Bieberbach})  on entire integer-valued functions. The uniqueness combined with Theorem \ref{rec_inh} makes it possible to find the solution of the equation \eqref{EQ} (see Examples \ref{ex4}-\ref{ex6}). 

The graphs presented in this paper were generated using the Desmos graphing calculator.

\section{Equation over an arbitrary ring}\label{sec-arbitrary}
Let $R$ be a commutative ring with identity, let $E$ be a module over $R$, and let $A:\ E\rightarrow E$ and $B:\ E\rightarrow E$ be commuting linear operators on this module. 

\begin{proposition}\label{main}
	Suppose that $f\in E$  and $Bf=0$. If the equation $Au=0$ has only the trivial solution and the equation $Au=f$ has a solution, then this solution satisfies the condition $Bu=0$.
\end{proposition}

\begin{proof}
	Indeed, if $u$ is a solution to the equation $Au=f$, then $BAu=Bf=0$. On the other hand, due to the commutativity, $BAu=ABu=0$. Since $Au=0$ has only the trivial solution, we obtain that $Bu=0$.
\end{proof}

Let $S$ be the left shift operator on the module of sequences $R^{\mathbb{N}_0}$, i.e. $S\{x_n\}_{n=0}^\infty=\{x_{n+1}\}_{n=0}^\infty$.

\begin{definition}\label{g-p}
	Let $b_i\in R$ and $B=\sum\limits_{i=0}^\ell {b_iS^i}$. The sequence $f=\{f_n\}_{n=0}^\infty$ is called $B$-generalized periodic if it satisfies the equality $Bf=0$, i.e., 
	\begin{equation}\label{eq_f-0}
		b_0f_n+b_1f_{n+1}+\ldots+b_\ell f_{n+\ell}=0,\ n\in\mathbb{N}_0.
	\end{equation}
	A sequence will be called generalized periodic if it is \(B\)-generalized periodic for some \(B\).
\end{definition}

\begin{remark}
	Note that an eventually periodic sequence with a possibly nonempty preperiod of length $m$ with period $\ell$ is $B$-generalized periodic for $b_0=b_1=\ldots=b_{m-1}=0, b_m=-1, b_{m+\ell}=-1$, and $b_{m+i}=0$ for all $1\leq i\leq \ell-1$.
	
	A geometric progression $\{\lambda q^n\}_{n=0}^\infty$ is $B$-generalized periodic for $\ell=1$, $b_0=-q, b_1=1$.
	
	We also claim that the sum of two generalized periodic sequences is generalized periodic. Indeed, let sequences $f_1$ and $f_2$ be $B_1$- and $B_2$-generalized periodic respectively with the operators $B_1, B_2$, i.e. $B_1f_1=0$ and $B_2f_2=0$. Then $B_1B_2f_1=0$ and $B_2B_1f_2=0$, so $B_1B_2(f_1+f_2)=0$.
	
	It follows that for any polynomial $P(x)\in R[x]$ the sequence $\{P(n)\}_{n=0}^\infty$ is generalized periodic, because it is a sum of sequences $\{n^k\}$, each of which is generalized periodic by the binomial identity $(n+1)^k=\sum\limits_{i=0}^{k}\binom{k}{i}n^{k-i}$. 
	
	Quasi-polynomial sequences (see \cite[Section 4]{GGP-2023}) are generalized periodic, as $(n+1)^k\cdot q^{n+1}=q\sum\limits_{i=0}^{\ell}\binom{k}{i}n^{\ell-i}q^{n}$.
\end{remark}

\begin{theorem}\label{rec_inh}
	Suppose that the sequence $\{f_n\}_{n=0}^\infty$ is $B$-generalized periodic for some $B=\sum\limits_{i=0}^\ell {b_iS^i}$. Let the homogeneous equation
	\begin{equation}\label{EQ-hom}
		a_mw_{n+m}+a_{m-1}w_{n+m-1}+\ldots+a_1w_{n+1}+a_0w_n=0,\ a_m\neq 0,\ n\in\mathbb{N}_0.
	\end{equation}
	have only the trivial solution in the module of sequences $R^{\mathbb{N}_0}$. Then, if there exists a solution $\{w_n\}_{n=0}^\infty$ of the equation \eqref{EQ}, it is $B$-generalized periodic, i.e. $\{w_n\}$ satisfies the recurrence relation
	$$
	b_0w_n+b_1w_{n+1}+\ldots+b_lw_{n+\ell}=0,\ n\in\mathbb{N}_0.
	$$
\end{theorem}

\begin{proof}
	Let $A=\sum\limits_{i=0}^m a_iS^i$ and $B=\sum\limits_{i=0}^\ell b_iS^i$. Then the equation \eqref{EQ} can be rewritten as $Aw=f$, and the condition \eqref{eq_f-0} as $Bf=0$. Then Theorem \eqref{rec_inh} is a direct consequence of Theorem \eqref{main}, since $A$ and $B$ commute.
\end{proof}

\begin{corollary}\label{cor}
	Suppose the conditions of Theorem \ref{rec_inh} hold. Then, if for each $n$ the system of $\ell+m+1$ linear equations
	\begin{equation}\label{syst}
		\left\{\begin{array}{rrrlcl}
			a_0w_n+&a_1w_{n+1}+&\ldots&+a_mw_{n+m}	& = & f_n \\
			a_0w_{n+1}+&a_1w_{n+2}+&\ldots&+a_mw_{n+m+1}	& = & f_{n+1} \\
			\vdots	& & & & & \\
			a_0w_{n+\ell}+&a_1w_{n+\ell+1}+&\ldots&+a_mw_{n+m+\ell}	& = & f_{n+\ell} \\
			b_0w_n+&b_1w_{n+1}+&\ldots&+b_\ell w_{n+\ell}&=&0\\
			\vdots	& & & & & \\
			b_0w_{n+m-1}+&b_1w_{n+m}+&\ldots&+b_\ell w_{n+m+\ell-1}&=&0\\	
		\end{array}\right.
	\end{equation}
	has a solution $(w_n,\ldots,w_{n+m+\ell})^\intercal$ over the ring $R$, then the sequence of the first terms $\{w_n\}$ of the solutions satisfies \eqref{EQ}.
\end{corollary}

\begin{example} Consider the equation 
	\begin{equation}\label{EQ-example-1}
		b(z)w_{n+1}(z)+f_n(z)=a(z)w_n(z),
	\end{equation}
	where $a(z),b(z),f_n(z)\in K[z]$ are polynomials with coefficients in some field $K$ of characteristic zero. If there exists a root of $b(z)$ that is not a root of $a(z)$, i.e., there exists $z_0$ such that $a(z_0)\neq 0$ and $b(z_0)=0$, then there exists at most one solution of \eqref{EQ-example-1} over the ring $R=K[z]$ (see \cite{G-2021}). Then, according to Theorem \ref{rec_inh}, if the sequence $f_n(z)$ is $B$-generalized periodic with $B=\sum\limits_{i=0}^l b_i(z)S^i$, then the solution of this equation is also $B$-generalized periodic.
	
	For example, if $a(z)=1$, $b(z)=z-1$, $f_n(z)=\sum\limits_{j=0}^{\alpha} A_jz^{n+j}$, then the equation \eqref{EQ-example-1} is
	$$(z-1)w_{n+1}(z)+\sum\limits_{j=0}^{\alpha} A_jz^{n+j}=w_n(z).$$
	Then $f_n(z)$ is generalized periodic and $f_{n+1}(z)=zf_n(z)$, so the solution of \eqref{EQ-example-1}, if it exists, must be such that $w_{n+1}(z)=zw_n(z)$.
	
	Then the system \eqref{syst} has the form
	\begin{equation}
		\left\{\begin{array}{r}
			(z-1)w_{n+1}(z)+\sum\limits_{j=0}^{\ell} A_jz^{n+j}=w_n(z)\\
			w_{n+1}(z)=zw_n(z)
		\end{array}\right.
	\end{equation}
	Over the field of rational functions, this system always has a solution
	$$w_n(z)=-(z^2-z-1)^{-1}\sum\limits_{j=0}^{\ell} A_jz^{n+j}.$$
	It is a sequence of polynomials only if $\sum\limits_{j=0}^{\ell} A_jz^{j}$ has roots $\frac{1-\sqrt{5}}{2}$ and $\frac{1+\sqrt{5}}{2}$.
\end{example}

The following theorem is a direct consequence of Theorem \ref{rec_inh} for recurrence relations with the invertible first coefficient.
\begin{theorem}\label{mainth}
	Suppose the sequence $\{f_n\}_{n=0}^\infty$ is $B$-generalized periodic for some $B=\sum\limits_{i=0}^\ell b_iS^i$ and $b_\ell$ is invertible. Then if the system 
	\begin{equation}\label{syst1}
		\left\{\begin{array}{rrrlcl}
			a_0w_0+&a_1w_{1}+&\ldots&+a_mw_{m}	& = & f_0 \\
			a_0w_{1}+&a_1w_{2}+&\ldots&+a_mw_{m+1}	& = & f_1 \\
			\vdots	& & & & & \\
			a_0w_{\ell-1}+&a_1w_{\ell}+&\ldots&+a_mw_{m+\ell-1}	& = & f_{\ell-1} \\
			b_0w_0+&b_1w_{1}+&\ldots&+b_\ell w_{\ell}&=&0\\
			\vdots	& & & & & \\
			b_0w_{m-1}+&b_1w_{m}+&\ldots&+b_\ell w_{m+\ell-1}&=&0\\	
		\end{array}\right.
	\end{equation}
	has a solution over the ring $R$, then the sequence, recursively defined by the equation
	$$w_{n+\ell}=-b_\ell^{-1}(b_{\ell-1}w_{n+\ell-1}+\ldots+b_0w_n)$$
	with the initial values $w_0, \ldots, w_{\ell-1}$ found from \eqref{syst1}, satisfies the equation \eqref{EQ}.
\end{theorem}

Now let $b_\ell=1$. If the system \eqref{syst1} has a solution over $R$, then the sequence $\{w_n\}$ is $B$-generalized periodic. Therefore, it is enough to find the first terms of $\{w_n\}$. We consider some cases of difference equations of the form 
\begin{equation}\label{eq_recc}
	a_mw_{n+m}+\ldots+a_1w_{n+1}+a_0w_n=f_n,\mbox{where } 	f_{n+\ell}=\sum\limits_{i=0}^{\ell-1} b_if_{n+i},\ n\in\mathbb{N}_0.
\end{equation}
Provided that the obtained initial terms belong to the ring $R$ (that is, the expressions in the denominators are invertible elements of $R$), the solutions are given in the table \ref{tab:recurrences} in Appendix A.

\begin{example}
	Consider the equation
	$$6w_{n+2}=7w_{n+1}-w_n+f_n,\mbox{ where } f_{n+2}=f_{n+1}+f_n$$
	over the ring of integers.
	
	We cannot apply Theorem \ref{rec_inh} because the homogeneous equation $6w_{n+2}=7w_{n+1}-w_n$ has non-zero solutions, for example, $\{w_n\}=\{1\}$.
	
	However, the sequence that satisfies the relation $w_{n+2}=w_{n+1}+w_n$ can still be a solution to the equation. Then
	$$\left\{\begin{array}{cc}
		6w_2=7w_1-w_0+f_0  \\
		6w_3=7w_2-w_1+f_1  \\
		w_2=w_1+w_0 \\
		w_3=w_2+w_1 
	\end{array}\right.$$
	Solving this system, we find $w_0=\frac{f_0-f_1}{8},\ w_1=\frac{f_0+7f_1}{48}$. Then we get the other terms of this sequence  from the recurrence relation $w_{n+2}=w_{n+1}+w_n$.
	For example, if $f_1=-7, f_0=1$, we get
	
	$$w_0=1,\ w_1=-1,\ w_{n+2}=w_{n+1}+w_n.$$
\end{example}
\section{Equation over rings with quasi-norm}\label{sec-quasi}

Now let $R$ be a commutative integral domain. We define the quasi-norm induced by the non-Archimedean quasi-valuation (see \cite{Anjom-Hosseini} and \cite{ShS}).

\begin{definition}\label{quasi-norm-def}
	We say that a function $|\cdot|:\ R\rightarrow [0,+\infty)$ is a non-Archimedean quasi-norm if it satisfies the following conditions
	\begin{enumerate}
		\item $|x|=0$ if and only if $x=0$;
		\item  $|xy|\leq|x|\cdot|y|$ for all $x,y\in R$;
		\item  $|x+y|\leq \max\{|x|,|y|\}$ for all $x,y\in R$.
	\end{enumerate}
\end{definition}

\begin{remark}
	If we write down the equality instead of the inequality $|xy|\leq|x|\cdot|y|$, this function would be a non-Archimedean norm (sometimes it is called a valuation).
\end{remark}

Throughout this section, we restrict our attention to rings for which $|x|\leq 1$ for all $x\in R$.
Note that if an element $x$ is invertible in $R$ then $|x|=1$. Indeed, $|1|\leq |1|^2$, so $|1|=1$. Therefore $1=|x x^{-1}|\leq |x|\cdot|x^{-1}|\leq 1$, so $|x|=1$.

In the article \cite{G-2021}, we obtain sufficient conditions for the uniqueness and existence of a solution of the equation \eqref{EQ} in the complete valuation ring with non-Archimedean norm $|\cdot|$. This theorem also holds for quasi-norm with the same proof. We will state this theorem here, with a few changes in notation.

\begin{theorem}[{\cite[Theorems 1 and 2]{G-2021}}]\label{th-from-v}
	Let the integral domain $R$ be complete with respect to $|\cdot|$ and $|x|\leq 1$ for all $x\in R$. If $a_0$ is invertible and $|a_j|<1$ for all $1\leq j\leq m$, then the equation
	\begin{equation}\label{-EQ}
		a_mw_{n+m}+\ldots+a_1w_{n+1}+f_n=a_0w_n,\ a_j\in R,\ f_n\in R
	\end{equation}
	has a unique solution over $R$
	\begin{equation}\label{m-sol}
		w_n=\sum\limits_{j=0}^{\infty} {y_jf_{n+j}},\ n=0,1,2,\ldots,
	\end{equation}
	where the sequence $\{y_j\}$ is the unique solution of the system
	\begin{equation}\label{m-probl}
		\left\{\begin{array}{rl}
			a_0y_0=1,&\\
			a_0y_j=a_1y_{j-1}+a_2y_{j-2}+\ldots+a_jy_0,& j=1,\ldots,m-1\\
			a_0y_{j}=a_1y_{j-1}+a_2y_{j-2}+\ldots+a_my_{j-m},& j=m,m+1,m+2,\ldots
		\end{array}\right.
	\end{equation}
	and the series \eqref{m-sol} converges in $R$ with respect to $|\cdot|$.
\end{theorem}

\begin{remark} If the non-homogeneity $f_n$ is $B$-generalized periodic and the conditions of Theorem \ref{th-from-v} hold, it follows that the solution is $B$-generalized periodic directly.
	
	Indeed, since $f_{n+\ell}=-b_\ell^{-1}(b_{\ell-1}f_{n+\ell-1}+\ldots+b_0f_n)$ for any $n$, 
	\begin{multline*}
		w_{n+\ell}=\sum\limits_{i=0}^{\infty} {y_if_{n+\ell+i}}=\sum\limits_{i=0}^{\infty} {y_i-b_\ell^{-1}(b_{\ell-1}f_{n+i+\ell-1}+\ldots+b_0f_{n+i})a_0} =\\
		=-b_\ell^{-1}(b_{\ell-1}\sum\limits_{i=0}^{\infty} y_if_{n+i+\ell-1}+b_{\ell-2}\sum\limits_{i=0}^{\infty} y_if_{n+i+\ell-2}+\ldots+b_0\sum\limits_{i=0}^{\infty} y_if_{n+i})=\\
		=-b_\ell^{-1}(b_{\ell-1}w_{n+\ell-1}+\ldots+b_0w_n).
	\end{multline*}
\end{remark}

The following theorem applies to a ring equipped with a non-Archimedean quasi-norm, not necessarily complete.

\begin{theorem}\label{non-complete} Let $R$ be a ring with non-Archimedean quasi-norm and $|x|\leq 1$ for all $x\in R$. Suppose $|a_j|<1$ for all $1\leq j\leq m$, $a_0$ is invertible, $f_n$ is $B$-generalized periodic with $B=\sum\limits_{i=0}^\ell b_iS^i$ and $b_\ell$ is invertible, and the system \eqref{syst1} has a solution over $R$. Then the equation \eqref{-EQ} has a unique solution \eqref{m-sol} over $R$, such that the corresponding series converge with respect to $|\cdot|$.
\end{theorem}

\begin{proof}
	Consider $\bar{R}$ -- the completion of $R$ with respect to $|\cdot|$. Then $\bar{R}$ is complete with respect to the corresponding non-Archimedean quasi-norm and $|x|\leq 1$ for all $x\in \bar{R}$. By the previous theorem this equation has the unique solution over $\bar{R}$. Since the assumptions of Theorem \ref{mainth} are satisfied, the equation \eqref{EQ} has a unique solution in $R^{\mathbb{N}_0}$. Also $\{y_j\}$ that solves the system \eqref{m-probl} tends to zero (see proof of {\cite[Theorem 2]{G-2021}}), so the series \eqref{m-sol} converge in $\bar{R}$.
	
	Let $\{w_n\}_{n=0}^\infty\in R^{\mathbb{N}_0}$ be the solution of \eqref{EQ}. Let us show that the sum of the series \eqref{m-sol} equals $w_n$.
	
	Assume that $y_j=0$ for all $j<0$, for all $i\leq m$ and $j\in\mathbb{N}_0$. Let $A_i^j=\sum\limits_{s=0}^{m-i} a_{i+s}y_{j-s}$. 
	Note that it has the following properties
	\begin{enumerate}
		\item $A_i^0=a_iy_0$ for any $i$;
		\item $A_m^{j}=a_my_j$ for any $j$;
		\item $A_i^{j+1}=a_iy_{j+1}+A_{i+1}^j$ for any $j$ and $i$;
		\item $A_1^j=\sum\limits_{s=0}^{m-1} a_{s+1}y_{j-s}=a_0y_{j+1}$ for any $j$ and $i$;
		\item since $y_i\rightarrow 0$ as $i\rightarrow +\infty$, $A_i^j\rightarrow +\infty$ as $j\rightarrow +\infty$ for any $i$.
	\end{enumerate}
	
	Let us prove by induction for $j$, that
	\begin{equation}\label{ind}
		w_n=\sum\limits_{i=0}^{j} {y_if_{n+i}}+\sum\limits_{i=1}^{m} {A_i^jw_{j+n+i}}
	\end{equation}
	for all  $j\in \mathbb{N}_0$.
	For $j=0$, multiplying \eqref{EQ} by $y_0$, we get
	$$a_0y_0w_n=f_ny_0+\sum\limits_{i=1}^{m} {a_iy_0w_{n+i}}$$
	Using the property 1, as $a_0y_0=1$, we get
	$w_n=y_0f_n+\sum\limits_{i=1}^{m} {A_i^0w_{n+i}}.$
	
	Suppose that the equality \eqref{ind} for some $j$. Then
	$$w_n=\sum\limits_{i=0}^{j} {y_if_{n+i}}+A_1^jw_{n+1+j}+\sum\limits_{i=2}^{m} {A_i^jw_{n+i+j}}$$
	By the property 4, $A_1^j$ can be replaced by $a_0y_{j+1}$. Also since the sequence $w_n$ is the solution of $\eqref{-EQ}$, 
	$a_0w_{n+1+j}=f_{n+1+j}+\sum\limits_{i=1}^{m} a_iw_{n+i+j+1}$. We obtain
	\begin{multline*}
		w_n=\sum\limits_{i=0}^{j} {y_if_{n+i}}+y_{j+1}f_{n+1+j}+y_{j+1}\sum\limits_{i=1}^{m} a_iw_{n+i+j+1}+\sum\limits_{i=1}^{m-1} {A_{i+1}^jw_{n+i+j+1}}=\\=\sum\limits_{i=0}^{j+1} {y_if_{n+i}}+\sum\limits_{i=1}^{m-1} (A_{i+1}^j+y_{j+1}a_i)w_{n+i+j+1}+a_my_{j+1}w_{n+m+j+1}.
	\end{multline*}
	By properties 2 and 3 we can replace $A_{i+1}^j+y_{j+1}a_i$ by $A_i^{j+1}$ and $a_my_{j+1}$ by $A_m^{j}$. Then we get
	$$w_n=\sum\limits_{i=0}^{j+1} {y_if_{n+i}}+\sum\limits_{i=1}^{m} A_i^{j+1}w_{n+i+(j+1)}.
	$$
	By induction, we have proved \eqref{ind} for all $j$. Since the quasi-norm is non-Archimedean by property 5,
	\begin{multline*}|\sum\limits_{i=1}^{m} {A_i^jw_{j+n+i}}|\leq \max_{i=1}^m\{|A_i^jw_{j+n+i}|\}\leq [w_n\in R \Rightarrow |w_n|\leq 1]\leq\\
		\leq \max_{i=1}^m\{|A_i^j|\}\rightarrow 0 \mbox{ as } j\rightarrow \infty\end{multline*}
	Therefore, $w_n=\lim_{j\rightarrow +\infty} \left(\sum\limits_{i=0}^{j} {y_if_{n+i}} +\sum\limits_{i=1}^{m} {A_i^jw_{j+n+i}}\right)= \sum\limits_{i=0}^{\infty} {y_if_{n+i}}.$ 
\end{proof}

Let us consider some examples of rings for which it is possible to introduce a non-Archimedean quasi-norm. Let $R$ be a commutative ring with identity and let $\mathcal{I}$ be its ideal. Then define  $v:R\to\mathbf{N}_0$ by
$$v(x)=\left\{\begin{array}{ccc}\sup\{k\in\mathbf{N}_0:x\in \mathcal{I}^k\},\quad x\not=0\\ \infty,\quad x=0\end{array}\right.$$

Denote $e^{-\infty}=0$. If $\bigcap_n \mathcal{I}^n=\{0\}$, then $|x|=e^{-\infty}=0$ if and only if $x=0$. Then $v$ is a non-Archimedean quasi-valuation (see \cite{ShS}, \cite{Anjom-Hosseini}). Consider the quasi-norm $|x|=e^{-v(x)},\quad x\in R.$ This quasi-norm induces an $\mathcal{I}$-adic topology on the ring $R$ (see \cite[Section III, \S2]{Bourbaki}).

By the Krull Intersection Theorem \cite[Chapter III, \S 3.2]{Bourbaki}, for any local Noetherian ring one can introduce an $\mathcal{I}$-adic quasi-valuation, where  $\mathcal{I}$ is the maximal ideal of the ring.

Under the assumptions of Theorem \ref{th-from-v} or Theorem \ref{non-complete} there are two ways to obtain a solution of \eqref{EQ} with generalized periodic non-homogeneity. This allows us to find the sums of certain series converging in the $\mathcal I$-adic topology, as demonstrated by the following theorem.

\begin{theorem}\label{p-sums}
	Suppose $R$ is a local Noetherian integral domain with maximal ideal $\mathcal{I}$ and $p\in \mathcal{I}, p\neq 0$. Let us consider the $B$-generalized periodic with $B=-S^{\ell+1}+\sum\limits_{i=0}^\ell b_iS^i$ sequence $\{f_n\}_{n=0}^\infty, f_n\in R$. Then the series $\sum\limits_{n=0}^\infty p^nf_{n}$ converges in the $\mathcal{I}$-adic topology to the following element of $R$
	$$\sum\limits_{n=0}^\infty p^nf_{n}=\frac{f_0 B_{\ell-1}+f_1p B_{\ell-2}+\ldots+f_{\ell-1}p^
		{\ell-1} B_0+f_\ell p^\ell}{B_{\ell}},$$
	where $B_j=-1+\sum\limits_{n=0}^{j} b_{\ell-n}p^{n+1},\, j=0,1,...,n$ are invertible elements of $R$.
\end{theorem}
\begin{proof}
	Let us consider the following difference equation
	\begin{equation}\label{p-eq}
		pw_{n+1}+f_n=w_n.
	\end{equation} 

The corresponding system is
	$$\left\{\begin{array}{l}
		-pw_{1}+w_0=f_0  \\
		-pw_{2}+w_{1}=f_1  \\
		-pw_{3}+w_{2}=f_2  \\
		\vdots\\
		-pw_{\ell+1}+w_{\ell}=f_{\ell}\\		
		w_{\ell+1}=b_{\ell}w_{\ell}+b_{\ell-1}w_{\ell-1}+b_{\ell-2}w_{\ell-2}+\ldots+b_1w_1+b_0w_0
	\end{array}\right.$$
	
	By definition, let
	$$\widetilde{B}_j=\left(\begin{array}{ccccc}
		1 & -p & \ldots & 0 & 0 \\
		0 & 1 & \ldots & 0 & 0 \\
		\vdots & \vdots & \ddots & \vdots & \vdots \\
		0 & 0 & \ldots & 1 & -p \\
		b_{\ell-j} & b_{\ell-j+1} & \ldots & b_\ell & -1
	\end{array}\right).$$
	
	Denoting $B_j=\det \widetilde{B}_j$, we obtain that $B_j=B_{j-1}+b_{\ell-j}p^{j+1}$. Thus, $B_j=-1+\sum\limits_{n=0}^{j} b_{\ell-n}p^{n+1}$.
	
	It is well known that if $x$ is an element of a local ring, then $x$ or $x-1$ is a unit, so $B_\ell$ is invertible.
	
	Finding the solution of \eqref{p-eq} using Cramer's rule, we obtain, that $w_0=\frac{B_{\ell,1}}{B_{\ell}}=\frac{\det\widetilde{B}_{\ell,1}}{\det\widetilde{B}_{\ell}}$, where $\widetilde{B}_{\ell,1}$ is the matrix obtained from $\widetilde{B}_{\ell}$ by replacing the first column with the vector $f=(f_0,f_1,\ldots,f_{\ell},0)^\top$.
	
	We get that 
	\begin{multline*}
		B_{n,1}=\left|\begin{array}{ccccc}
			f_0 & -p & \ldots & 0 & 0 \\
			f_1 & 1 & \ldots & 0 & 0 \\
			\vdots & \vdots & \ddots & \vdots & \vdots \\
			f_{\ell} & 0 & \ldots & 1 & -p \\
			0 & b_1 & \ldots & b_\ell & -1
		\end{array}\right|=f_0 B_{\ell-1}+f_1p B_{\ell-2}+\ldots+f_{\ell-1}p^
		{\ell-1} B_0+f_\ell p^\ell
	\end{multline*}
	
	 Since this system has a unique solution in $R$, the conditions of Theorem \ref{th-from-v} hold. Therefore the first term of the unique solution of \eqref{p-eq} in $R$ is equal to $\sum\limits_{n=0}^\infty p^nf_{n}$. Indeed,  $a_0=1, a_1=p$, so $y_\ell=p^\ell$.\\
\end{proof}

\begin{remark}
We note that $B_{\ell}=-1+\sum\limits_{n=0}^{\ell} b_{\ell-n}p^{n+1}=-\mathcal{X}(\frac{1}{p})\cdot p^{\ell+1}$, where $\mathcal{X}(x)$ is the characteristic polynomial of the recurrence relation \eqref{eq_f-0} in the field of fractions of $R$.
\end{remark}

\begin{remark}
	A fundamental example of a local Noetherian integral domain is the ring of $p$-adic integers $\mathbb Z_p$. Let \(p\) be a prime.	Then $\mathbb Z_p$ is a local Noetherian domain with maximal ideal $\mathcal{I}=p\mathbb Z_p$, and the $\mathcal{I}$-adic topology on $\mathbb Z_p$ coincides with the standard $p$-adic topology (see \cite[7.6, Exercise 11 and 16.2]{DF}). As a consequence, this theorem also holds for the ring of $p$-adic integers.
\end{remark}

\begin{remark}
	Let $R$ be the $p$-localization $R=\mathbb Z_{(p)}=\{\frac{q}{r}:\,r \mbox{ is not divisible by } p\}$ of the ring of integers. Since this ring is local, if all $f_n\in \mathbb Z_{(p)}\subset\mathbb Z_p$, then $\sum\limits_{n=0}^\infty p^nf_{n}$ with generalized periodic $\{f_n\}$ converges in $p$-adic topology to the element of $\mathbb Z_{(p)}$. 
\end{remark}

\begin{example} Let $p$ be a prime and $R$ be the ring of $p$-adic integers $\mathbb{Z}_p$. Consider the equation $-pw_{n+1}+w_n=f_n$, where $f_n$ is the Fibonacci sequence, i.e., $f_{n+2}=f_{n+1}+f_{n}$, $f_0=1, f_1=1$.
	
	Then the initial values of the solution satisfy
	$$\left\{\begin{array}{cc}
		-pw_{1}+w_0=1  \\
		-pw_{2}+w_{1}=1  \\
		w_2=w_1+w_0
	\end{array}\right.$$
	We get that $w_0=\frac{1}{1-p-p^2}\in \mathbb{Z}_p$, i.e.
	$\sum\limits_{n=0}^\infty p^nf_{n}=\frac{1}{1-p-p^2} \mbox{ in } \mathbb{Z}_p.$
\end{example}

\section{Equations over the ring of integers}\label{sec-integers}

Now let $R=\mathbb{Z}$. In \cite{Martseniuk}, results concerning the uniqueness of solutions to the difference equation \eqref{EQ} were obtained. Combined with Corollary \ref{cor}, these results yield the following corollaries.

Let us consider the characteristic polynomial of \eqref{EQ} over $\mathbb{C}$
\begin{equation}\label{char}
	\mathcal{X}(\lambda)=a_m\lambda^m+a_{m-1}\lambda^{m-1}+\ldots+a_1\lambda+a_0.
\end{equation}

In what follows, we assume that $a_0\neq 0$, since otherwise the order of the equation can be reduced.

\begin{corollary}
	Let $\{f_n\}$ be $B$-generalized periodic (i.e. $\{f_n\}$ satisfies \eqref{eq_f-0}) and the factorization of the characteristic polynomial \eqref{char} into primitive irreducible polynomials over $\mathbb{Z}$ contains no polynomial with leading coefficient equal to $\pm 1$. Then there exists no more than one integer solution of the equation \eqref{EQ}. If \eqref{EQ} has an integer solution, then this solution satisfies the system \eqref{syst}.
	If, additionally, $b_\ell=\pm1$, then a solution of \eqref{EQ} over $\mathbb{Z}$ exists if and only if \eqref{syst1} has an integer solution.
\end{corollary}

\begin{corollary}
	Let $\{f_n\}$ be $B$-generalized periodic and all roots $\lambda_j\neq 1$ of the characteristic polynomial \eqref{char} satisfy the inequality $|\lambda|<1$. Then there exists no more than one integer solution of the equation \eqref{EQ}. If \eqref{EQ} has an integer solution, then this solution satisfies the system \eqref{syst}.
	If, additionally, $b_\ell=\pm1$, then a solution of \eqref{EQ} over $\mathbb{Z}$ exists if and only if \eqref{syst1} has an integer solution.
\end{corollary}

In \cite{dopovidi}, the sufficient conditions for the uniqueness of solutions to the equation \eqref{EQ} were obtained as consequences of the theorems of P\'{o}lya and Pisot on integer-valued entire functions. For completeness, we will present them here.

\begin{theorem}\label{Polya1}
	Let $\{f_n\}$ be $B$-generalized periodic and all roots $\lambda_j\neq 1$ of the characteristic polynomial of the equation \eqref{EQ} satisfy the inequality $$\sqrt{\log^2|\lambda_j|+(\arg{\lambda_j})^2}< \log 2, \mbox{ where } \arg \lambda_j \in (-\pi,\pi].$$
	Then there exists no more than one integer solution of the equation \eqref{EQ}. If \eqref{EQ} has an integer solution, then this solution satisfies the system \eqref{syst}.
	If, additionally, $b_\ell=1$, then a solution of \eqref{EQ} over $\mathbb{Z}$ exists if and only if \eqref{syst1} has an integer solution.
\end{theorem}
\begin{proof}
	The uniqueness theorem was formulated in the article \cite[Cor.3]{dopovidi}. For completeness, we present its proof. The proof is based on P\'{o}lya's theorem for the integer-valued entire functions. According to P\'{o}lya's theorem (see \cite[Ch.1, \S 5, 10]{Cahen-Chabert}), if $A(z):\mathbb{C}\rightarrow \mathbb{C}$ is an entire function such that $A(\mathbb{N})\subseteq \mathbb{Z}$ and
	\begin{equation}\label{Polya}
		\limsup_{r\rightarrow +\infty} \frac{\log |A|_r}{r}<\log 2,\mbox{ where } |A|_r=\sup_{|z|\leq r} |A(z)|,
	\end{equation}
	then $A(z)$ must be a polynomial.
	
	The general solution of the homogeneous equation \eqref{EQ-hom} over $\mathbb{C}$ is
	\begin{equation}\label{eq_polyi_sol}
		w_n=\sum\limits_{j=1}^m (C_{j_1}+C_{j_2}n+\ldots+C_{j_{r_j}}n^{r_j-1})\lambda_j^n,
	\end{equation}
	where $\lambda_j$ are the roots of $\mathcal{X}(\lambda)$ with the multiplicity $r_j$.
	
	We now turn to the question of uniqueness of solutions of the homogeneous equation, which guarantees the uniqueness of the solution to \eqref{EQ}.
	
	Since $a_0\neq 0$, we have that $\lambda_j\neq 0$ for all $j$. If there exists a root $\lambda_{j}\in \mathbb{Z}$, then there exists a non-trivial integer-valued solution $\{w_n\}=\{\lambda_{j}^n\}$.
	Suppose now that $\lambda_j\ne\in\mathbb{Z}$ for all $j$.
	Then the entire function $A(z)=\sum\limits_{j=1}^m (C_{j_1}+C_{j_2}z+\ldots+C_{j_{r_j}}z^{r_j-1})\lambda_j^z$ has only integer values for $z\in \mathbb{N}_0$. 
	
	The inequality \eqref{Polya} means that the exponential type of the function $A(z)$ is less than $\log 2$. The exponential type of the polynomial equals 0 and exponential type of the sum of the functions is obviously not greater than the maximum of exponential types of these functions (see, for example, \cite[Lecture 1]{Levin}). Therefore, the exponential type of the function $A(z)$ is not greater than the maximum of the exponential types of $$
	\lambda_j^z=e^{(\log \lambda_j)z}.$$
	Here and throughout the paper, for a complex number \(z\neq 0\), \(\log z\) denotes the principal branch of the complex logarithm, defined by
	\[
	\log z=\log|z|+i\arg z,\qquad -\pi<\arg z\le\pi.
	\]
	Since $|\log \lambda_j|= \sqrt{\log^2|\lambda_j|+\arg^2{\lambda_j}} < \log 2$ for all roots of $\mathcal{X}(\lambda)$, it follows that $A(z)$ has the exponential type less than $\log 2$.
	
	Under these conditions P\'{o}lya's theorem yields that $A(z)$ must be a polynomial. Since no $\lambda_j$ equals $0$ or $1$, all $C_j=0$. It follows that the homogeneous equation \eqref{EQ-hom} has only the trivial solution.
	
	Then the solution of the equation \eqref{EQ} is unique. Thus, Theorem \ref{rec_inh} yields that if the solution exists, it must be $B$-generalized periodic. According to Corollary \ref{cor}, this solution solves the system \eqref{syst} and the initial values of the solution should satisfy the system \eqref{syst1}.
\end{proof}

Theorem \ref{Polya1} can be generalized by means of Pisot's theorem (\cite[6.3, Theorem 6.3.1]{Bieberbach}), which states that if $A(z):\mathbb{C}\rightarrow \mathbb{C}$ is an entire function such that
\begin{equation}\label{Pisot_eq}
	A(\mathbb{Z})\subseteq \mathbb{Z},\ \ \limsup_{r\rightarrow +\infty} \frac{\log |A|_r}{r}<0.8,\mbox{ where } |A|_r=\sup_{|z|\leq r} |A(z)|,
\end{equation}
then $A(z)$ has the form
$$P(z)=\sum\limits_{j=1}^{s} \beta_j^zP_j(z),$$
where $P_j(z)$ are polynomials with the algebraic coefficients and $\beta_1=1, \beta_2=2, \beta_3=\frac{3+i\sqrt{3}}{2}, \beta_4=\frac{3-i\sqrt{3}}{2}.$

\begin{theorem}\label{Pisot}
	Let $\mathcal{X}(\lambda)$ be the characteristic polynomial of the equation \eqref{EQ}, and let the inhomogeneity be of the generalized periodic form \eqref{eq_f-0}. Let $\lambda_j$ be the roots of this polynomial. Suppose that all $\lambda_j$ belong to 
	\begin{equation}\label{set08}\left\{z\in \mathbb{C}: |\log z|=\sqrt{\log^2|z|+\arg^2{z}}< 0.8\right\}\setminus\left\{1,2,\frac{3+i\sqrt{3}}{2},\frac{3-i\sqrt{3}}{2}\right\}.
	\end{equation}
	
	Then, if \eqref{EQ} has an integer solution, then this solution satisfies the system \eqref{syst}.
	If additionally $b_\ell=1$, then a solution exists if and only if \eqref{syst1} has an integer solution.
\end{theorem}

\begin{figure}
	\centering
	\includegraphics[width=0.5\linewidth]{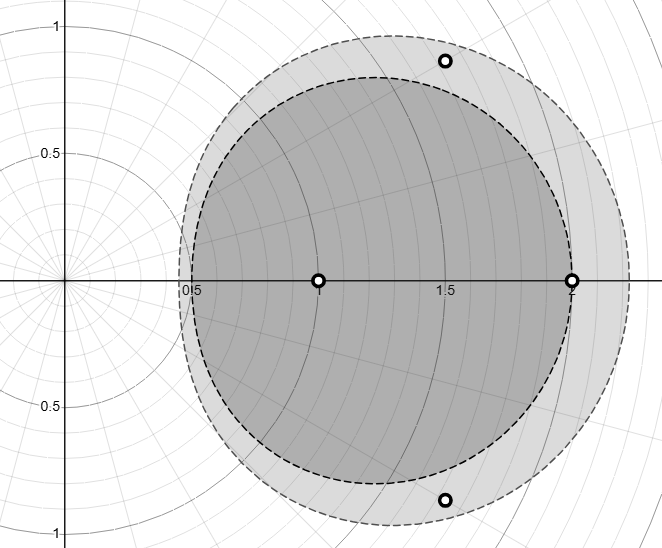}
	\caption[Domain]{Set $\{z\in \mathbb{C}: \sqrt{\log^2|z|+\arg^2{z}}< \log 2\}\setminus \{1\}$ for Theorem \ref{Polya1} and the larger set $\{z\in \mathbb{C}: \sqrt{\log^2|z|+\arg^2{z}}< 0.8\}\setminus\{1,2,\frac{3+i\sqrt{3}}{2},\frac{3-i\sqrt{3}}{2}\}$ for Theorem \ref{Pisot}.}
	\label{fig:range1}
\end{figure}

The set in this theorem is larger than the one in Theorem \ref{Polya1}, as can be seen in the Figure \ref{fig:range1}.

We first establish the following lemma and its corollary, which will be used to derive conditions on the coefficients of the characteristic polynomial. This lemma is of independent interest and, to the best of the authors' knowledge, has not previously been stated or proved in the literature.

\begin{lemma}\label{lemma_geom}
	Let $0<\mu<\pi$. Then the disk $\{z\in\mathbb{C}: \ |z-\cosh \mu|<\sinh \mu\}$ lies inside the set $\{z\in\mathbb{C}: \ |\log z|< \mu\}$. 
\end{lemma}

The proof of this lemma is deferred to the Appendix B.

\begin{corollary}
	Set $\mu=0.8$. If the leading principal minors of the Hurwitz matrix (see \cite[pp.225--230]{Gantmacher}) of the polynomial 
	$$\tilde{\mathcal{X}}(\omega)=a_m(e^{-\mu}-\omega e^\mu)^m+\ldots+a_1(e^{-\mu}-\omega e^\mu)(1-\omega)^{m-1}+a_0(1-\omega)^m$$
	have the same sign as $\sum\limits_{j=0}^{m} a_je^{-j\mu}$,
	then all roots of the characteristic polynomial \eqref{char} lie inside the set $\{z\in \mathbb{C}: \sqrt{\log^2|z|+\arg^2{z}}< 0.8\}.$ 
\end{corollary}

\begin{figure}[h]
	\centering
	\includegraphics[width=0.45\linewidth]{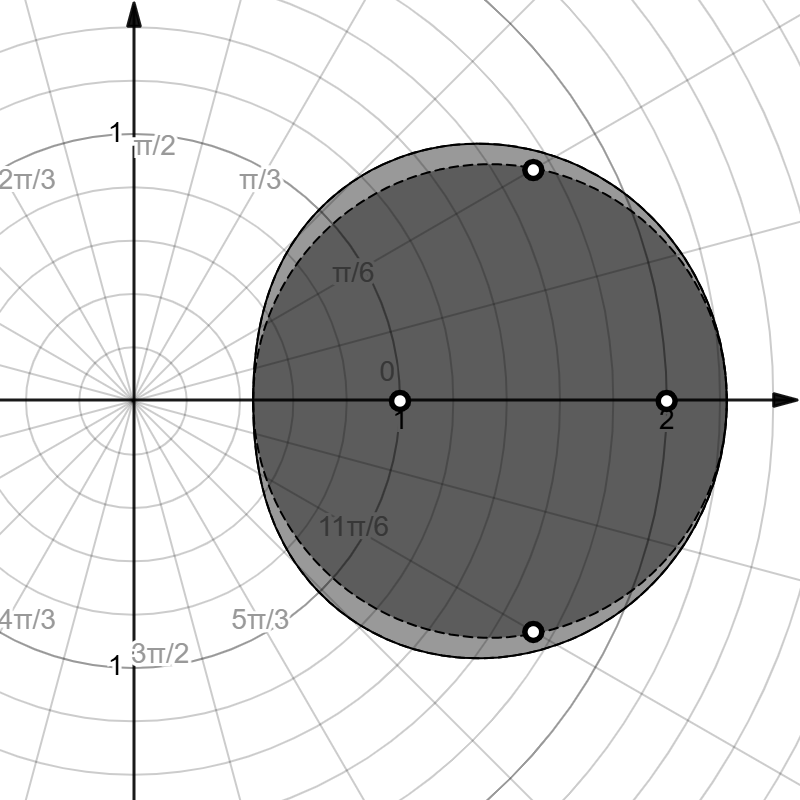}
	\caption{The disk $\{z\in\mathbb{C}\ : \ |z-\cosh \mu|<\sinh \mu\}$ lies inside the set $\{z\in\mathbb{C}\ : \ |\log z|\leq \mu\}$.}
	\label{fig:range}
\end{figure}

\begin{proof}
	Let us consider the linear fractional transformation 
	\begin{equation}\label{mapping}
		\lambda = \frac{e^{-\mu}-\omega e^\mu}{1-\omega}.
	\end{equation}
	This transformation maps the left half-plane $\text{Re}(w) < 0$ onto the disk $|z-\cosh \mu|<\sinh \mu$.
	
	Indeed, it maps $0$, $i$ and $-i$ onto the circle $|z-\cosh \mu|=\sinh \mu$.
	If we substitute $\omega=0$ in this expression, we get $\lambda=e^{-\mu}=\cosh \mu-\sinh \mu$. If we substitute $\omega=\pm i$, we get $\lambda=\frac{e^{-\mu}\mp i e^\mu}{1\mp i}=\frac{e^\mu+e^{-\mu}\mp i(e^{-\mu}-e^\mu)}{2}=\cosh \mu \mp i\sinh \mu$. For $\omega = \infty$ we get $\lambda=e^\mu$. These points lie on the circle.
	
	Substituting this linear fractional transformation into the characteristic polynomial, we get
	$$\mathcal{X}\left(\frac{e^{-\mu}-\omega e^\mu}{1-\omega}\right)=
	\sum\limits_{j=0}^m
	a_j\left(\frac{e^{-\mu}-\omega e^\mu}{1-\omega}\right)^j.$$
	
	The roots of $\mathcal{X}(\lambda)$ coincide with roots of the polynomial 
	$$\tilde{\mathcal{X}}(\omega)=a_m(e^{-\mu}-\omega e^\mu)^m+\ldots+a_1(e^{-\mu}-\omega e^\mu)(1-\omega)^{m-1}+a_0(1-\omega)^m.$$

If this polynomial has all roots in the left half-plane, then the polynomial $\mathcal{X}(\lambda)$ has all roots inside the disk $|z-\cosh \mu|=\sinh \mu$.

By the Routh--Hurwitz theorem (\cite[pp.225--230]{Gantmacher}), all roots of the polynomial $\tilde{\mathcal{X}}(\omega)$ with the positive constant term lie in the left half-plane if the leading principal minors of the Hurwitz matrix are positive.
\end{proof}

\begin{remark}
The inverse transformation from disk to the left half-plane is $\omega=\frac{e^{-\mu}-\lambda}{e^\mu-\lambda}$. Points 1, 2 and $\frac12(3\pm i\sqrt{3})$ map to $-e^{-\mu}, \frac{e^{-\mu}-2}{e^\mu-2}$ and $\frac{e^{-\mu}-\frac12(3\pm i\sqrt{3})}{e^\mu-\frac12(3\pm i\sqrt{3})}$. Hence, if any of the roots of the polynomial $\tilde{\mathcal{X}}(\omega)$ do not coincide with $-e^{-\mu}, \frac{e^{-\mu}-2}{e^\mu-2}$ or $\frac{e^{-\mu}-\frac12(3\pm i\sqrt{3})}{e^\mu-\frac12(3\pm i\sqrt{3})}$, then the roots of the polynomial $\mathcal{X}(\omega)$ lie inside the set \eqref{set08}.
\end{remark}

\begin{example}\label{ex4} For $m=2$ we have
$$\mathcal{X}(\lambda)=a_2(e^{-\mu}-\omega e^\mu)^2+a_1(e^{-\mu}-\omega e^\mu)(1-\omega)+a_0(1-\omega)^2=0.$$

Then
$$\omega^2-\frac{2(a_2+a_1\cosh{\mu}+a_0)}{a_0+a_1e^\mu+a_2e^{2\mu}}\omega+\frac{a_2e^{-2\mu}+e^{-\mu}a_1+a_0}{a_0+a_1e^\mu+a_2e^{2\mu}}=0.$$
This polynomial has both roots in the left half-plane if the leading principal minors of the Hurwitz matrix are positive:
$-\frac{2(a_2+a_1\cosh{\mu}+a_0)}{a_0+a_1e^\mu+a_2e^{2\mu}}>0$ and $\frac{a_2e^{-2\mu}+e^{-\mu}a_1+a_0}{a_0+a_1e^\mu+a_2e^{2\mu}}>0$.

Let us find examples of coefficients for which the equation has only the zero solution. We fix $\mu=0.8$, as for Theorem \ref{Pisot}. For fixed $a_0$, we plot the regions in the $(a_1, a_2)$-plane, where $a_1$ and $a_2$ are the horizontal and vertical coordinates, respectively.

\begin{figure}[h]
	\centering
	\begin{tabular}{ccc}
		\includegraphics[width=0.25\linewidth]{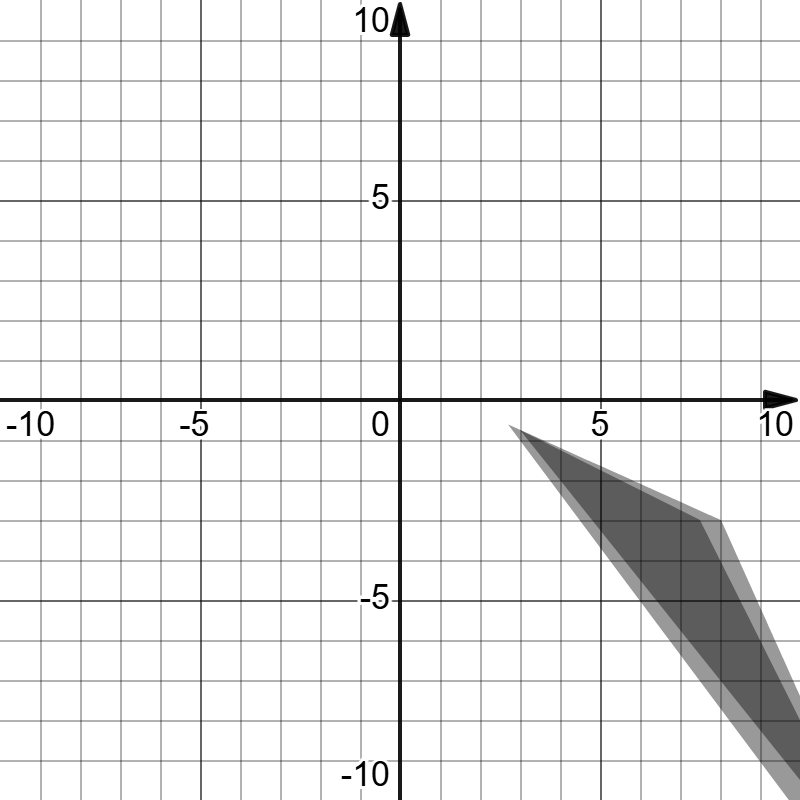}
		& \includegraphics[width=0.25\linewidth]{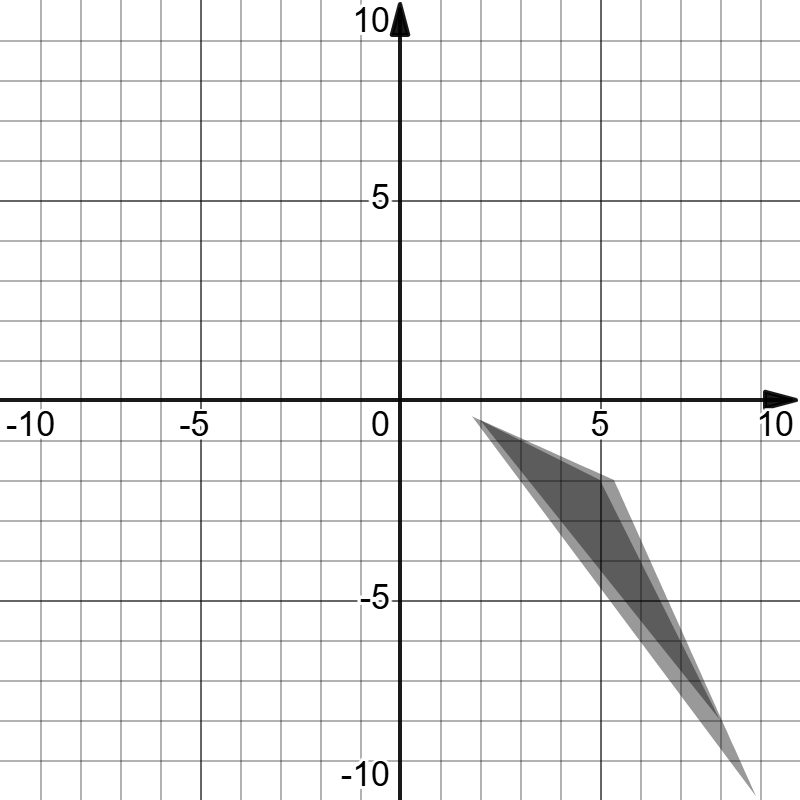} & \includegraphics[width=0.25\linewidth]{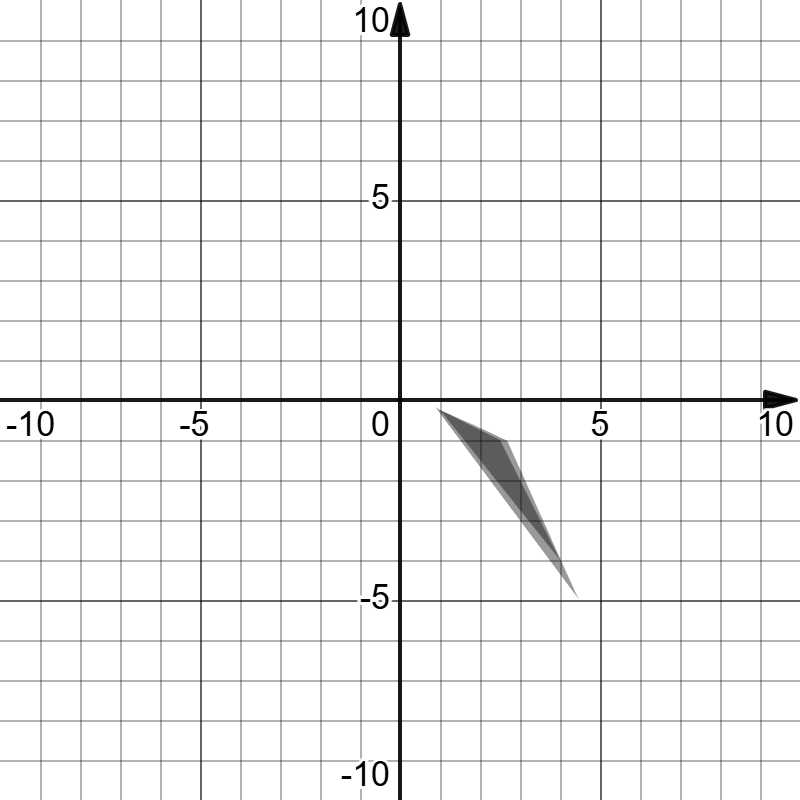} \\
		$a_0=-3$	& $a_0=-2$ & $a_0=-1$  \\
		\includegraphics[width=0.25\linewidth]{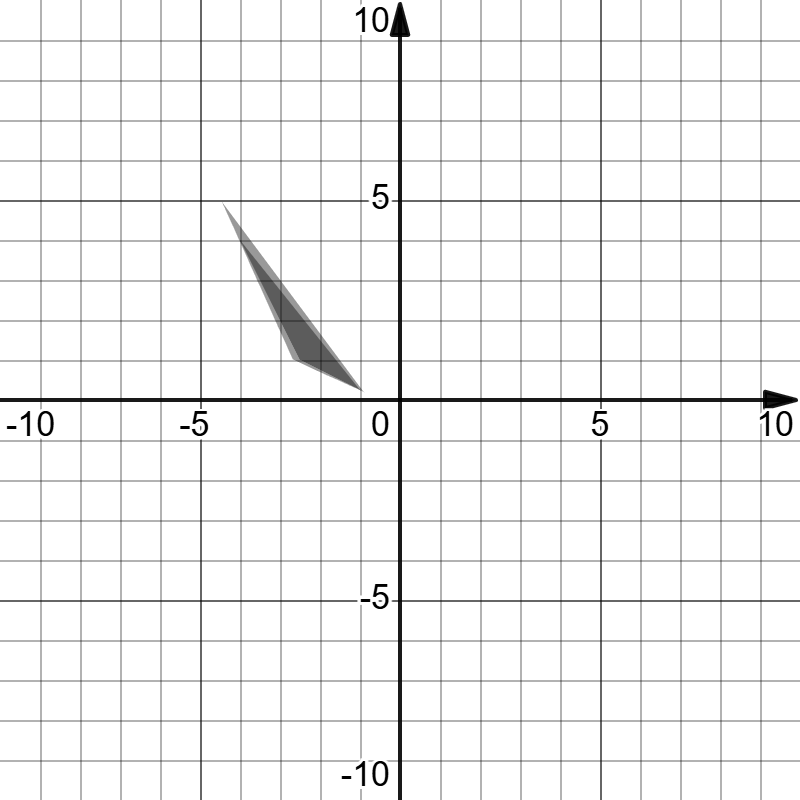}	& \includegraphics[width=0.25\linewidth]{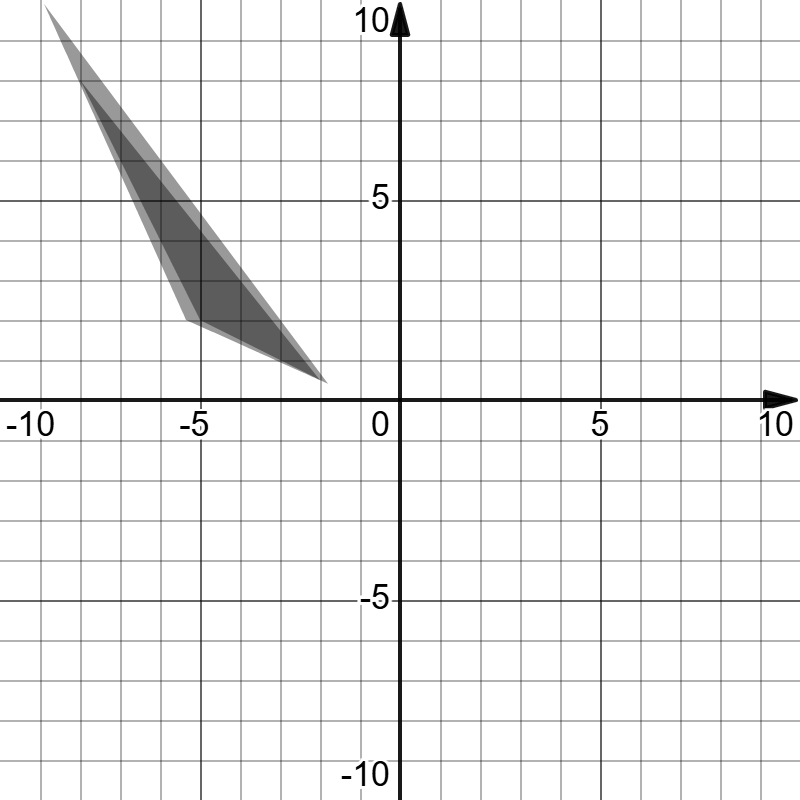} & \includegraphics[width=0.25\linewidth]{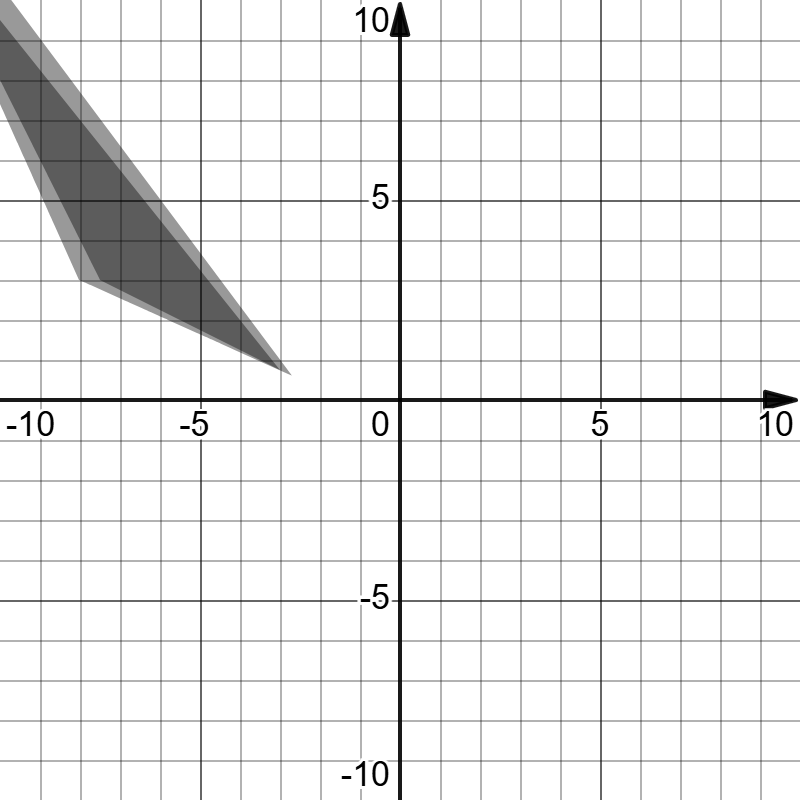} \\
		$a_0=1$	& $a_0=2$ & $a_0=3$  \\
	\end{tabular}
	\caption{Admissible regions in the \((a_1,a_2)\)-plane for which both roots of the characteristic equation lie in the disk \(\{z\in\mathbb C:|z-\cosh \mu|<\sinh \mu\}\), for \(\mu=\log 2\) (inner regions) and \(\mu=0.8\) (outer regions), with different \(a_0\).}
	\label{fig:ranges}
\end{figure} 
\end{example}
\begin{example}\label{ex5} For $m=3$ we have
\begin{multline*}
	\mathcal{X}(\lambda)=a_3(e^{-\mu}-\omega e^\mu)^3+a_2(e^{-\mu}-\omega e^\mu)^2(1-\omega)+a_1(e^{-\mu}-\omega e^\mu)(1-\omega)^2+a_0(1-\omega)^3=\\
	=-(a_3e^{3\mu}+a_2e^{2\mu}+a_1e^\mu+a_0)\omega^3+(3a_3e^\mu+(e^{2\mu}+2)a_2+(e^{-\mu}+2)a_1e^\mu+3a_0)\omega^2-\\
	-(3a_3e^{-\mu}+(e^{-\mu}+2)a_2+(e^\mu+2)a_1e^{-\mu}+3a_0)\omega+(a_3e^{-3\mu}+a_2e^{-2\mu}+a_1e^{-\mu}+a_0)
\end{multline*}
Then Hurwitz determinants equal

$\Delta_1=-(3a_3e^{-\mu}+(e^{-\mu}+2)a_2+(e^\mu+2e^{-\mu})a_1+3a_0),$

$\Delta_2=-(3a_3e^{-\mu}+(e^{-\mu}+2)a_2+(e^\mu+2e^{-\mu})a_1+3a_0)(3a_3e^\mu+(e^{2\mu}+2)a_2+(e^{-\mu}+2e^\mu)a_1+3a_0)+(a_3e^{3\mu}+a_2e^{2\mu}+a_1e^\mu+a_0)(a_3e^{-3\mu}+a_2e^{-2\mu}+a_1e^{-\mu}+a_0),$

$\Delta_3=-\Delta_2\cdot (a_3e^{3\mu}+a_2e^{2\mu}+a_1e^\mu+a_0)$.

If $\Delta_1, \Delta_2, \Delta_3$ and $(a_3e^{-3\mu}+a_2e^{-2\mu}+a_1e^{-\mu}+a_0)$ have the same sign, then all roots of the characteristic polynomial lie inside the disk $\{z\in\mathbb{C}\ : \ |z-\cosh \mu|<\sinh \mu\}$.
\end{example}
\begin{example}\label{ex6}
Consider the equation 
$$13w_{n+2}-14w_{n+1}+5w_n=f_n,\mbox{ where } f_{n}=f_{n-1}+f_{n-2}$$
in the ring of integers. Let us find the parameters $f_0, f_1$, for that this equation is solvable over $\mathbb Z$.

\begin{figure}[h]
	\centering
	\includegraphics[width=0.4\linewidth]{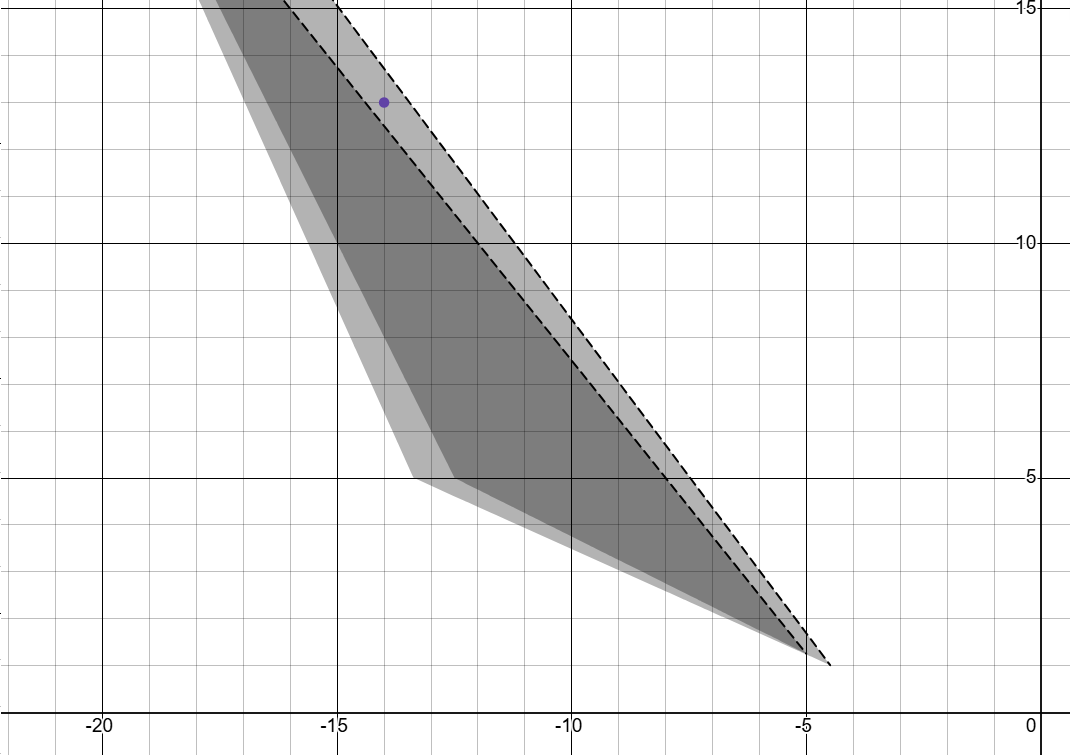}\qquad \includegraphics[width=0.4\linewidth]{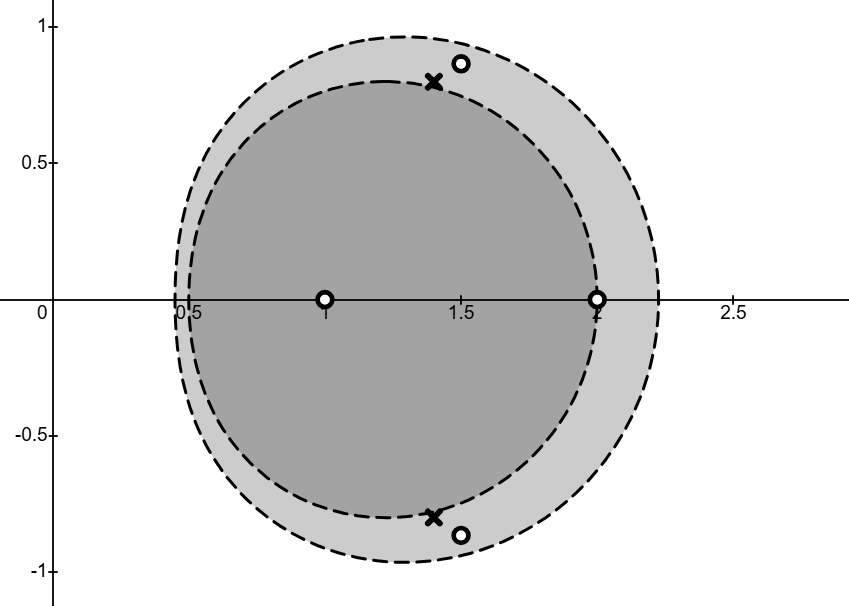}
	\caption{$(a_1,a_2)$-plane with the admissible regions for $\mu=0.8$ (outer region) and for $\mu=\log 2$ (inner region) of the parameters, for that the roots of $\mathcal{X}(x)$ lies inside the disk $\{z\in\mathbb{C}\ : \ |z-\cosh \mu|<\sinh \mu\}$ and the point $(-14,13)$ (on the left);\\
			the disks $\{z\in\mathbb{C}\ : \ |z-\cosh \mu|<\sinh \mu\}$ for  $\mu=\log 2$ (inner disk) and for $\mu=0.8$ (outer disk) with removed points $\{1,2,\frac{3+i\sqrt{3}}{2},\frac{3-i\sqrt{3}}{2}\}$ and roots of the characteristic polynomial $\mathcal{X}(\lambda)=13\lambda^2-14\lambda+5$ (on the right).}
	\label{fig:rangeexampleplane}
\end{figure} 

Plotting the $(a_1,a_2)$-plane for $a_0=5$, we can see that the point $(-14,13)$ is inside the region for $\mu=0.8$ and outside the region for $\mu=\log 2$ (see the left part of Figure \ref{fig:rangeexampleplane}). Indeed, the characteristic polynomial
$$\mathcal{X}(\lambda)=13\lambda^2-14\lambda+5$$
has roots $\lambda_{1,2}=\frac{14\pm 8i}{26}$. In this case the conditions of Pisot's theorem hold, as shown on the right in Figure \ref{fig:rangeexampleplane}.

Then, applying Theorem \ref{rec_inh}, we obtain that if the equation in question has an integer solution, then the relation $w_{n+2}=w_{n+1}+w_n$ holds for any positive integer $n$. Then
$$\left\{\begin{array}{cc}
	13w_2=14w_1-5w_0+f_0  \\
	13w_3=14w_2-5w_1+f_1  \\
	w_2=w_1+w_0 \\
	w_3=w_2+w_1 
\end{array}\right.$$
Solving this system, we find $$w_0=\frac{f_1+17f_0}{305},\ w_1=\frac{f_0+18f_1}{305},\ w_{n+2}=w_{n+1}+w_n.$$
Note that as $f_0+18f_1\ \equiv\ 17f_0+f_1\ \mbox{ mod } 305$, $w_0$ and $w_1$ are integers if and only if $f_1\ \equiv 18f_0\ \mbox{ mod } 305$. 
In this case the sequence $\{w_n\}$ is unique integer solution of $13w_{n+2}=14w_{n+1}-5w_n+f_n,\ f_{n+2}=f_{n+1}+f_n$.
\end{example}
\begin{appendices}
\newpage
\section{Solutions of equation \eqref{eq_recc}}\label{secA1}

\begin{table}[h]
	\caption{Recurrence relations and initial values for different values of $m$ and $\ell$.}
	\label{tab:recurrences}
	\begin{tabular*}{\textwidth}{@{\extracolsep\fill}ccl}
		\toprule
		$m$ & $\ell$ & Recurrence relation and initial values \\
		\midrule
		$m=1$ & $\ell=1$ &
		$\begin{aligned}
			w_n &= b_0w_{n-1},\\
			w_0 &= \frac{f_0}{a_1b_0+a_0}.
		\end{aligned}$
		\\[0.3cm]
			\midrule
			
		$m=1$ & $\ell=2$ &
		$\begin{aligned}
			w_n &= b_0w_{n-2}+b_1w_{n-1},\\
			w_0 &= \frac{a_1f_0b_1-a_1f_1+a_0f_0}
			{-a_1^2b_0+a_1a_0b_1+a_0^2},\\
			w_1 &= \frac{-a_1f_0b_0+a_0f_1}
			{-a_1^2b_0+a_1a_0b_1+a_0^2}.
		\end{aligned}$
		\\[0.3cm]
			\midrule
			
		$m=1$ & $\ell=3$ &
		$\begin{aligned}
			w_n &= b_0w_{n-3}+b_1w_{n-2}+b_2w_{n-1},\\
			w_0 &= \frac{-a_1^2f_0b_1-a_1^2f_1b_2+a_1^2h
				+a_1a_0f_0b_2-a_1a_0f_1+a_0^2f_0}
			{a_1^3b_0-a_1^2a_0b_1+a_1a_0^2b_2+a_0^3},\\
			w_1 &= \frac{a_1^2f_0b_0+a_1a_0f_1b_2-a_1a_0h+a_0^2f_1}
			{a_1^3b_0-a_1^2a_0b_1+a_1a_0^2b_2+a_0^3},\\
			w_2 &= \frac{a_1^2f_1b_0-a_1a_0f_0b_0-a_1a_0f_1b_1+a_0^2h}
			{a_1^3b_0-a_1^2a_0b_1+a_1a_0^2b_2+a_0^3}.
		\end{aligned}$
		\\[0.3cm]
			\midrule
			
		$m=2$ & $\ell=1$ &
		$\begin{aligned}
			w_n &= b_0w_{n-1},\\
			w_0 &= \frac{f_0}{a_2b_0^2+a_1b_0+a_0}.
		\end{aligned}$
		\\[0.3cm]
			\midrule
			
		$m=2$ & $\ell=2$ &
		$\begin{aligned}
			w_n &= b_0w_{n-2}+b_1w_{n-1},\\
			w_0 &= \frac{a_2f_0b_1^2+a_2f_0b_0-a_2f_1b_1+a_1f_0b_1-a_1f_1+cf_0}
			{a_2^2b_0^2-a_2a_1b_0b_1+a_2a_0b_1^2+2a_2a_0b_0-a_1^2b_0+ba_0b_1+a_0^2},\\
			w_1 &= \frac{-a_2f_0b_0b_1+a_2f_1b_0-bf_0b_0+a_0f_1}
			{a_2^2b_0^2-a_2a_1b_0b_1+a_2a_0b_1^2+2a_2a_0b_0-b^2b_0+a_1a_0b_1+a_0^2}.
		\end{aligned}$
		\\[0.3cm]
		\botrule
	\end{tabular*}
\end{table}

\section{Proofs of Lemma \ref{lemma_geom}}\label{secA2}

In this appendix, we give two proofs of Lemma \ref{lemma_geom}. Although this can be readily verified numerically, an analytical proof is technically involved and is provided below. For the subsequent results, it suffices to establish Lemma \ref{lemma_geom} for $\mu=0.8$, so in the following proof, we assume that $0<\mu<1$.

\begin{proof} Let $0<\mu<1$.
Consider the set $|\log z|<\mu$ and the disk $|z-\cosh \mu|<\sinh \mu$. The corresponding circle has two common points with the curve $|\log z|=\mu$ both on the real line $e^\mu$ and $e^{-\mu}$. We now verify that the disk lies inside $|\log z|\leq \mu$.

Fix the modulus $r$. The circle $|z|=r$ intersects $|\log z|=\mu$ at two conjugate points, for those $(\arg z)^2=\mu^2-\log^2r$.
The $x$-axes coordinate of these points is $r\cos(\sqrt{\mu^2-\log^2r})$. The circle $|z|=r$ intersects $|z-\cosh \mu|=\sinh \mu$ in two conjugate points with $x$-axes coordinate equals $\frac{1+r^2}{2\cosh \mu}$ (see Figure \ref{fig:ris2}).

\begin{figure}[h]
	\centering
	\includegraphics[width=0.3\linewidth]{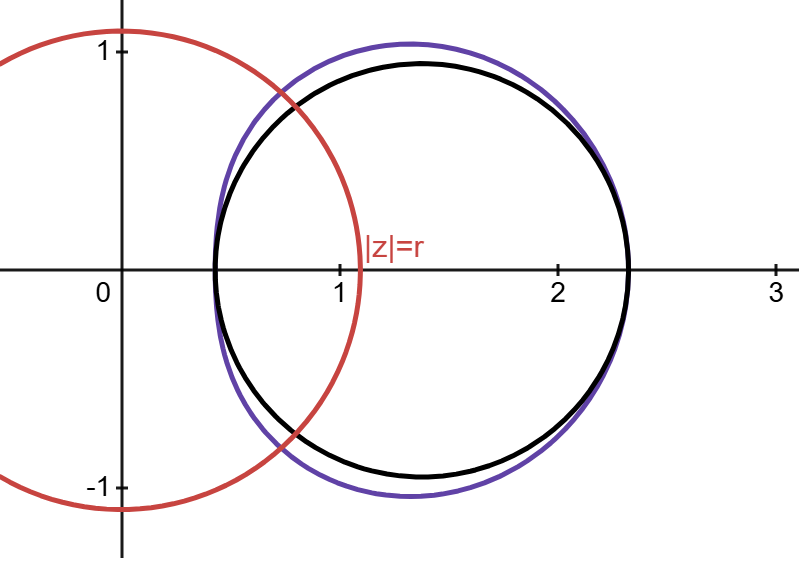}
	\caption{The circle $|z|=r$ intersects $|\log z|=\mu$ in two conjugate points with $x$-axes coordinate equals $r\cos(\sqrt{\mu^2-\log^2r})$. The circle $|z|=r$ intersects the circle $|z-\cosh \mu|=\sinh \mu$ in two conjugate points, with $x$-axes coordinate equals $\frac{1+r^2}{2\cosh \mu}$.}
	\label{fig:ris2}
\end{figure}

Now let us consider the function
\begin{equation}\label{funct}
	F(r)=r\cos(\sqrt{\mu^2-\log^2r})-\frac{1+r^2}{2\cosh \mu} \mbox{ for } r\in [e^{-\mu},e^\mu].
\end{equation}

Obviously, $F(r)=0$ for $r=e^\mu$ and $r=e^{-\mu}$.
The derivative of the function \eqref{funct} equals
\begin{equation}
	\left(\frac{F(r)}{r}\right)'_r=\frac{\log{r}\sin(\sqrt{\mu^2-\log^2r})}{r\sqrt{\mu^2-\log^2r}}-\frac{1-r^{-2}}{2\cosh \mu}
\end{equation}

The maximum value of $\sqrt{\mu^2-\log^2r}$ is $\mu$ at $r=1$. Therefore,  $\frac{\sin(\mu)}{\mu}<\frac{\sin(\sqrt{\mu^2-\log^2r})}{\sqrt{\mu^2-\log^2r}}<1$. Consequently,   $\frac{\log{r}\sin(\sqrt{\mu^2-\log^2r})}{r\sqrt{\mu^2-\log^2r}}$ is greater than $\frac{\log{r}}{r}\cdot\frac{\sin(\mu)}{\mu}$ on $(e^{-\mu},1)$ and less than $\frac{\log{r}}{r}\cdot\frac{\sin(\mu)}{\mu}$ on $(1,e^\mu)$.

On the other hand, we have
\begin{equation}\label{ineq2}
	\frac{1-r^{-2}}{2\cosh \mu}>\frac{\log{r}}{r}\cdot\frac{\sin(\mu)}{\mu} \mbox{ for } r\in (e^{-\mu},1),
\end{equation}

\begin{equation}\label{ineq1}
	\frac{1-r^{-2}}{2\cosh \mu}<\frac{\log{r}}{r}\cdot\frac{\sin(\mu)}{\mu}  \mbox{ for } r\in (1,e^\mu).
\end{equation}

Indeed, substituting $x=-\log r$, we obtain	$\frac{1-r^{-2}}{2\cosh \mu}=\frac{1-e^{2x}}{2\cosh \mu}$ and $\frac{\log{r}}{r}\cdot\frac{\sin(\mu)}{\mu}=-xe^r\frac{\sin(\mu)}{\mu}$. Then it is enough to prove that $\frac{\sinh x}{\cosh \mu}<x\frac{\sin \mu}{\mu}$. Since $e^{-\mu}<r$, wi have $x<\mu$, so $\frac{\sinh x}{x}<\frac{\sinh \mu}{\mu}$.

We have, that $\frac{\sinh x}{\cosh \mu}<x\frac{\sinh \mu}{\mu\cosh \mu}=x\frac{\tanh \mu}{\mu}<x\frac{\sin{\mu}}{\mu}$, since $\tanh \mu<\sin \mu $ for $0<\mu<1$. The inequality \eqref{ineq2} is proven in the same way.

The inequalities \eqref{ineq1} and \eqref{ineq2} mean that the curve $y=\frac{\log{r}\sin(\sqrt{\mu^2-ln^2r})}{r\sqrt{\mu^2-ln^2r}}$ intersects the curve $y=\frac{1-r^{-2}}{2\cosh \mu}$ only once on  $r\in [e^{-\mu}, e^\mu]$. So the derivative $	\left(\frac{F(r)}{r}\right)'_r$ equals 0 only once on $r\in [e^{-\mu}, e^\mu]$, and the function $\frac{F(r)}{r}$ equals 0 on the end points of this interval. Thus, $\frac{F(r)}{r}$ preserves the sign on this interval, so the function $F(r)$ also preserves the sign. It is easy to check that $	\left(\frac{F(e^{r})}{r}\right)'_r\xrightarrow{r\rightarrow e^{-\mu}} \frac{-\mu}{e^{-\mu}}+\frac{e^{2\mu}-1}{2\cosh \mu}$ is negative. Indeed, $\frac{-\mu}{e^{-\mu}}+\frac{e^{2\mu}-1}{2\cosh \mu}=e^\mu(-\mu+\tanh \mu)<0$. Therefore, the function $F(r)$ is negative on the whole interval $[e^{-\mu}, e^\mu]$.

The function \eqref{funct} is negative for any $e^{-\mu}<r<e^\mu$, so the $x$-axes coordinate of the intersections of $|\log z|=\mu$ with the  circle $|z|=r$ is less than the $x$-axes coordinate of the intersections of $|z-\cosh \mu|=\sinh \mu$ with the same circle. It means that the circle $|z-\cosh \mu|=\sinh \mu$ lies inside $|\log z|\leq \mu$.
\end{proof}

We present below an alternative proof of Lemma \ref{lemma_geom}, valid for all $\mu\in(0,\pi)$. The proof was developed through discussions with Oleksandr Eremenko and Anna Vyshniakova and with the assistance of ChatGPT (OpenAI).

\begin{proof}
Let $R\in (0,\pi)$. We now claim that the domain $|\log z|<R$ contains $|z-\cosh R|<\sinh R$.

The curve $|\log z|=R$ can be parametrized as $z=e^{Re^{it}},\ t\in(-\pi,\pi]$. Both domains $|\log z|<R$ and $|z-\cosh R|<\sinh R$ are symmetric with respect to the real axis. Thus, it is enough to prove that $z=e^{Re^{it}},\ t\in(0,\pi]$ implies $|z-\cosh R|^2>\sinh^2 R$.

We have $z=e^{Re^{it}}=e^{R(\cos t+i\sin t)}=e^{R\cos t}(\cos(R\sin t)+i\sin(R\sin t))$.

Then
\begin{multline*}
	|z-\cosh R|^2-\sinh^2 R=\\
	=(e^{R\cos t}\cos(R\sin t)-\cosh R)^2+e^{2R\cos t}\sin^2(R\sin t)-\sinh^2 R=\\
	=e^{2R\cos t}-2e^{R\cos t}\cos(R\sin t)\cosh R+\cosh^2 R-\sinh^2 R=\\
	=e^{2R\cos t}-2e^{R\cos t}\cos(R\sin t)\cosh R+1.
\end{multline*}

As proved in Lemma \ref{lemma_ineq} below, $\cosh(R\cos t)>\cosh R\cos(R\sin t)$, therefore 
\begin{multline*}
	|z-\cosh R|^2-\sinh^2 R>e^{2R\cos t}-2e^{R\cos t}\cosh(R\cos t)+1=\\
	=e^{2R\cos t}-e^{R\cos t}(e^{R\cos t}+e^{-R\cos t})+1=0,
\end{multline*}
which proves Lemma \ref{lemma_geom}.
\end{proof}

\begin{lemma}\label{lemma_ineq}
For all $0<R<\pi$ and $0<t<\pi$, the inequality
\begin{equation}\label{ineqcos}
	\cosh(R\cos t)>\cosh R\cos(R\sin t)
\end{equation} holds.
\end{lemma}

\begin{proof}
Let us use the expansions of the cosine and hyperbolic cosine functions:
$$\cos x=\prod_{n=1}^{\infty} \left(1-\frac{4 x^2}{(2n-1)^2\pi^2}\right),\ \ \ \cosh x=\prod_{n=1}^{\infty} \left(1+\frac{4 x^2}{(2n-1)^2\pi^2}\right).$$

Then the right-hand side of the inequality
\begin{multline}\label{prods}
	\cosh R\cos(R\sin t)=\prod_{n=1}^{\infty} \left(1+\frac{4 R^2}{(2n-1)^2\pi^2}\right)\cdot \left(1-\frac{4 R^2\sin^2 t}{(2n-1)^2\pi^2}\right)=\\
	=\prod_{n=1}^{\infty} \left( 1+\frac{4 R^2}{(2n-1)^2\pi^2}-\frac{4 R^2\sin^2t}{(2n-1)^2\pi^2}-\frac{16 R^4\sin^2t}{(2n-1)^4\pi^4}\right)=\\
	=	\prod_{n=1}^{\infty}\left( 1+\frac{4 R^2}{(2n-1)^2\pi^2}\cos^2t-\frac{16 R^4\sin^2t}{(2n-1)^4\pi^4}\right).
\end{multline}
As the left-hand side of \eqref{ineqcos} is positive, it is enough to prove this inequality only for $R\sin t<\frac{\pi}{2}$. In this case we have $1-\frac{4R^2\sin^2t}{(2n-1)^2\pi^2}>1-\frac{1}{(2n-1)^2},$ i.e., $1-\frac{4R^2\sin^2t}{(2n-1)^2\pi^2}>0$ for any $n\in \mathbb{N}$. Now we see that all factors in the product of the right-hand side are positive.

Since every factor in the product of the right-hand side is greater than the corresponding factor in the product on the right-hand side, the entire infinite product on the left-hand side is greater than the one on the right-hand side.
\end{proof}
\end{appendices}
\backmatter

\bmhead{Acknowledgements}

Acknowledgments. The author is grateful to Oleksandr Eremenko and Anna Vyshniakova for helpful discussions and insightful suggestions.

%\section*{Declarations}
%
%Some journals require declarations to be submitted in a standardised format. Please check the Instructions for Authors of the journal to which you are submitting to see if you need to complete this section. If yes, your manuscript must contain the following sections under the heading `Declarations':
%
%\begin{itemize}
%\item Conflict of interest/Competing interests (check journal-specific guidelines for which heading to use)
%\item Ethics approval and consent to participate
%\item Consent for publication
%\item Data availability 
%\end{itemize}
%
%\noindent
%If any of the sections are not relevant to your manuscript, please include the heading and write `Not applicable' for that section. 

\bigskip


\bibliography{sn-bibliography}% common bib file
\end{document}